\documentclass[twocolumn]{article}

\usepackage{amsmath}
\usepackage{amssymb}
\usepackage{amsthm}
\usepackage[utf8]{inputenc}
\usepackage{url}
\usepackage{booktabs}
\usepackage{tikz}
\usepackage[colorlinks=true,linkcolor=blue,citecolor=blue,urlcolor=blue]{hyperref}

\hypersetup{pdftitle={Counting regions in a divided triangle and detecting primes in OEIS A332953},
	pdfauthor={Maxwell Shepherd},pdfkeywords={A332953, plane arrangements, concurrence, primes}}

\newtheorem{theorem}{Theorem}
\newtheorem{corollary}[theorem]{Corollary}
\newcommand{\seg}[2]{L_{#1,#2}}
\newcommand{\ind}[1]{\bigl[\,#1\,\bigr]}
\newcommand{\oeisentry}{\href{https://oeis.org/A332953}{\texttt{A332953}}}
\newcommand{\bits}{\mathbin{\&}}
\title{Counting Regions in a Divided Triangle\\and Detecting Primes in OEIS A332953}

\author{Maxwell Shepherd\\\texttt{msheph15@jh.edu}}

\date{}

\begin{document}

	\maketitle

	\begin{abstract}
	Divide two sides of a triangle into $n$ equal parts each and draw all segments between the marked points, including the vertices. Let $R(n)$ count the resulting regions. We express $R(n)$ exactly as a finite sum of divisibility tests by counting consecutive pairs of segments at each crossing. For $n\ge 5$ we prove that $R(n)-R(n-1)$ attains its upper bound $(n-1)^3+2n-1$ if and only if $n$ is prime. It follows that $R(n)$ is not eventually quasipolynomial and that its ordinary generating function has the unit circle as a natural boundary.
	\end{abstract}

	\section{The Counting Problem}

	The number of regions cut out by the diagonals of a regular polygon is polynomial on residue classes \cite[Theorem~2]{pr}. A similar question for a triangle has a different answer. Shannon and Sloane \cite{oeis} introduced the region count \oeisentry{} for equally spaced marks on the two equal sides of an isosceles triangle. Their entry records numerical values and notes the lack of a formula. The isosceles triangle graph of Blomberg, Shannon and Sloane \cite[Section~3]{bss} uses marks at reciprocal integers along the axes. For that configuration, Alekseyev, Basova and Zolotykh \cite[Theorem~13]{abz} gave totient-type closed forms for the numbers of cells, edges and vertices; the case of equal subdivisions is OEIS A332358. Closed forms of the same kind are known for the regions of a regular drawing of the complete bipartite graph $K_{n,n}$ \cite{legendre,griffiths}. Here the coordinates on the axes are consecutive integers.

	An invertible affine map preserves the subdivisions and the regions. We may therefore take the vertices to be $(0,0),(n,0),(0,n)$. Write $\seg ij$ for the segment from $(i,0)$ to $(0,j)$, where $1\le i,j\le n$. The triangle boundary is present at the outset. Since $\seg nn$ is the base, there are $n^2-1$ new segments. We count only the regions inside the triangle.

	For a statement $E$, write $[E]=1$ when $E$ is true and $[E]=0$ otherwise. An empty product equals one. Define
	\[
		H_i(a,b,c,d)=bd(i-a)+ac(b-i).
	\]

	\begin{theorem}\label{thm:count}
	For every integer $n\ge 1$,
	\begin{multline}\label{eq:count}
		R(n)=n^2+\sum_{1\le a<b\le n}\;\sum_{1\le c<d\le n}\\
		\prod_{i=a+1}^{b-1}\ind{H_i(a,b,c,d)\nmid icd(b-a)} .
	\end{multline}
	\end{theorem}

	The product tests whether $\seg ad$ and $\seg bc$ are consecutive among all segments through their crossing, ordered by the first endpoint. Dropping the tests gives the upper bound $U(n)=n^2+\binom n2^2$. The next result characterizes precisely when $R(n)$ increases by as much as $U(n)$ does.

	\begin{theorem}\label{thm:prime}
	For $n\ge 2$,
	\begin{equation}\label{eq:increment}
		R(n)-R(n-1)\le (n-1)^3+2n-1 .
	\end{equation}
	Equality holds exactly when $n$ is prime or $n=4$.
	\end{theorem}

	\section{Consecutive Pairs at a Crossing}

	\begin{proof}[Proof of Theorem~\ref{thm:count}]
	A new segment meeting earlier ones in $k$ distinct interior points adds $k+1$ regions. Indeed, the supporting lines cut the triangle into convex cells, and the $k+1$ open pieces of the segment each split a different cell. If $m_P$ segments pass through an interior crossing $P$, all but the first contribute one such point when inserted. Thus
	\begin{equation}\label{eq:regions}
		R(n)=n^2+\sum_P(m_P-1).
	\end{equation}
	The first indices of the segments at $P$ are distinct. In increasing order they give exactly $m_P-1$ consecutive pairs.

	Two segments cross internally precisely when their endpoint orders are reversed. Each unordered crossing pair therefore has a unique description $\seg ad,\seg bc$ with $a<b$ and $c<d$. Solving $x/a+y/d=x/b+y/c=1$ gives
	\begin{equation}\label{eq:xy}
		P=(x,y)=\left(\frac{ab(d-c)}{bd-ac},\frac{cd(b-a)}{bd-ac}\right).
	\end{equation}
	For $a<i<b$ the line through $(i,0)$ and $P$ has second intercept
	\begin{equation}\label{eq:j}
		j(i)=\frac{iy}{i-x}=\frac{icd(b-a)}{bd(i-a)+ac(b-i)} .
	\end{equation}
	Since $P$ lies in the interior of $\seg ad$, we have $0<x<a$ and $y>0$. Hence the function $iy/(i-x)$ decreases strictly from $d$ to $c$ on $[a,b]$. In particular the denominator is positive, and any integral value $j(i)$ at an intermediate integer $i$ is a valid mark. The pair is consecutive exactly when all these divisibility tests fail. Summing the products in \eqref{eq:count} now counts the sum in \eqref{eq:regions}.
	\end{proof}

	\begin{figure*}[t]
		\centering
		\begin{tikzpicture}[x=1cm,y=1cm,line cap=round,line join=round]
			\definecolor{deep}{RGB}{0,85,96}
			\definecolor{crossingcolor}{RGB}{175,62,22}
			\foreach \N/\shift in {6/0,10/6.3}{
				\begin{scope}[xshift=\shift cm]
					\foreach \k in {1,...,\N}{
						\coordinate (l\N-\k) at ({-2.05*\k/\N},{-3.60*\k/\N});
						\coordinate (r\N-\k) at ({ 2.05*\k/\N},{-3.60*\k/\N});
					}
					\draw[thick] (0,0)--(l\N-\N)--(r\N-\N)--cycle;
					\foreach \k in {1,...,\N}{
						\fill (l\N-\k) circle (1pt) node[left=1pt,font=\scriptsize] {\k};
						\fill (r\N-\k) circle (1pt) node[right=1pt,font=\scriptsize] {\k};
					}
					\ifnum\N=6
						\foreach \a/\b in {2/6,3/3,6/2}
							\draw[deep,very thick] (l6-\a)--(r6-\b);
						\fill[fill=crossingcolor,draw=white] (0,-1.80) circle (2.35pt);
					\else
						\foreach \a/\b in {3/9,4/6,5/5,8/4}
							\draw[deep,very thick] (l10-\a)--(r10-\b);
						\fill[fill=crossingcolor,draw=white] (0.205,-1.80) circle (2.35pt);
					\fi
				\end{scope}
			}
		\end{tikzpicture}
		\caption{Selected segments for $n=6$ and $n=10$. At left, $\seg26,\seg33,\seg62$ meet at $(3/2,3/2)$ and contribute two pairs. At right, $\seg39,\seg46,\seg55,\seg84$ meet at $(2,3)$ and contribute three.}
		\label{fig:pairs}
	\end{figure*}

	For $n=10$, grouping the $\binom{10}{2}^2=2025$ pairs by the rational coordinates in \eqref{eq:xy} gives $1755$ double, $74$ triple and $8$ quadruple crossings (Figure~\ref{fig:pairs}). These multiplicities account for all $1755+3\cdot74+6\cdot8=2025$ pairs. The region count is
	\[
		R(10)=100+1755+2\cdot74+3\cdot8=2027.
	\]

	\section{The Prime Criterion}

	\begin{proof}[Proof of Theorem~\ref{thm:prime}]
	There are $\binom n2^2$ crossing pairs. Put $D(n)=U(n)-R(n)$, the number of nonconsecutive pairs. Clearing the denominator in \eqref{eq:j} shows that a pair is nonconsecutive if and only if some integers $a<i<b$ and $c<j<d$ satisfy
	\begin{equation}\label{eq:relation}
		bd(i-a)(j-c)=ac(b-i)(d-j).
	\end{equation}
	For a fixed quadruple $(a,b,c,d)$ this condition is independent of $n$. Thus $D(n)-D(n-1)$ counts precisely the nonconsecutive pairs with $\max(b,d)=n$. In particular it is nonnegative, and \eqref{eq:increment} follows from $U(n)-U(n-1)=(n-1)^3+2n-1$.

	If $n$ is prime and $\max(b,d)=n$, the left side of \eqref{eq:relation} is divisible by $n$, while all four factors on the right are positive and smaller than $n$. Thus equality holds in \eqref{eq:increment}. For $n=4$, every $1\le a<i<b\le4$ satisfies $a(b-i)\le (i-1)(b-i)<b$, and likewise $c(d-j)<d$. Then $ac(b-i)(d-j)<bd\le bd(i-a)(j-c)$, so \eqref{eq:relation} has no solution and equality again holds in \eqref{eq:increment}.

	Conversely, let $n\ge6$ be composite. It suffices to construct a single solution of \eqref{eq:relation} with $b=n$. Suppose first that $n$ has an odd divisor $u>1$ with $n=uv$, $v\ge2$, and $n\ne6$. Set
	\begin{gather*}
		(a,i,b)=(v,v+1,uv),\\
		c=u,\quad d=uv-v-1,\quad j=\frac{c+d}{2}.
	\end{gather*}
	Indeed, $d-c=(u-1)(v-1)-2$ is even and positive, since the only excluded case with $(u-1)(v-1)=2$ is $(u,v)=(3,2)$. We have $a<i<b$ and $c<j<d<n$. Now $ac=b$, $b-i=d$, $i-a=1$ and $j-c=d-j$, which proves \eqref{eq:relation}.

	For $n=6$ take $(a,i,b)=(c,j,d)=(2,3,6)$. For a power of two $n\ge 8$, write $n=8t$ and take
	\[
		(a,i,b)=t(2,3,8),\qquad(c,j,d)=t(2,3,5).
	\]
	Both sides of \eqref{eq:relation} equal $40t^4$ in this last case. These constructions exhaust the composite integers $n\ge6$.
	\end{proof}

	For instance, $R(11)-R(10)=3048-2027=1021=10^3+21$. One step earlier, $R(10)-R(9)=694$, which is $54$ below $9^3+19$.

	\begin{corollary}\label{cor:gf}
	The sequence $R(n)$ is not eventually quasipolynomial. The ordinary generating function $\sum_{n\ge1}R(n)z^n$ has the unit circle as a natural boundary.
	\end{corollary}

	\begin{proof}
	If $R(n)$ eventually agreed with a polynomial on each residue class modulo $h$, so would $D(n)-D(n-1)$. One class contains infinitely many primes. Its difference polynomial would vanish identically. Yet for every sufficiently large prime $p$ in this class, $(h+1)p$ is a composite in the same class, a contradiction.

	The bounds $n^2\le R(n)\le U(n)$ give radius of convergence one. By the P\'olya--Carlson theorem \cite{carlson}, \cite[Theorem~1.1]{bgns}, a power series with integer coefficients and radius of convergence one either has the unit circle as a natural boundary or is rational. Suppose it is rational. By Fatou's lemma \cite{fatou}, \cite[Ch.~I, Lemma~II]{salem}, it equals $P/Q$ in lowest terms with $P,Q\in\mathbb{Z}[z]$ and $Q(0)=1$. The zeros of $Q$ are poles, so they satisfy $|z|\ge1$. The reversed polynomial $z^{\deg Q}Q(1/z)$ is therefore monic with integer coefficients, and its roots are nonzero and lie in the closed unit disk. By Kronecker's theorem \cite{kronecker}, they are roots of unity. Hence $Q$ divides $(1-z^h)^k$ for suitable positive $h,k$, and multiplying the series by $(1-z^h)^k$ gives a polynomial. The binomial expansion of $(1-z^h)^{-k}$ then gives an eventual quasipolynomial, which we have ruled out.
	\end{proof}

	\section{Computing the First Hundred Terms}

	Insert segments in increasing order of their first index. On $\seg bc$, the crossing with $\seg ad$ for $a<b$, $d>c$ lies on the ray from the origin of slope $y/x=(c/b)\cdot d(b-a)/(a(d-c))$ by \eqref{eq:xy}. Each positive slope determines one point on $\seg bc$. For fixed $b,c$ the factor $c/b$ is constant. Segments with equal first index do not cross internally, so counting distinct slopes gives
	\begin{multline}\label{eq:set}
		R(n)=n^2+\sum_{b=2}^n\,\sum_{c=1}^{n-1}\biggl|\biggl\{\frac{d(b-a)}{a(d-c)}:\\
		1\le a<b,\ c<d\le n\biggr\}\biggr| .
	\end{multline}
	For fixed $b,c$, process $d$ in increasing order. A reduced fraction seen for the first time at $d$ contributes to every $R(n)$ with $n\ge\max(b,d)$. The Python generator in Figure~\ref{fig:code} returns the pairs $(n,R(n))$.

	\begin{figure*}[t]
		\centering
		\begin{minipage}{0.6\textwidth}
		\small
\begin{verbatim}
from math import gcd

def regions(N):
    added = [0] * (N + 1)
    for b in range(2, N + 1):
        for c in range(1, N):
            seen = set()
            for d in range(c + 1, N + 1):
                old = len(seen)
                for a in range(1, b):
                    x, y = d*(b-a), a*(d-c)
                    g = gcd(x, y)
                    seen.add((x//g, y//g))
                added[max(b, d)] += len(seen) - old
    total = 0
    for n in range(1, N + 1):
        total += added[n]
        yield n, n*n + total
\end{verbatim}
		\end{minipage}
		\caption{Python generator for the pairs $(n,R(n))$, $1\le n\le N$, based on \eqref{eq:set}.}
		\label{fig:code}
	\end{figure*}

	The algorithm processes $\binom N2^2$ fractions and stores $O(N^2)$ at once. Equations \eqref{eq:count} and \eqref{eq:set} were evaluated independently through $N=100$. They agree with one another and with all 70 terms tabulated for \oeisentry{} \cite{table,oeis}. Table~\ref{tab:terms} continues the sequence.

	\begin{table*}[t]
		\centering
		\caption{Values of $R(n)$ for $71\le n\le100$.}
		\label{tab:terms}
		\small
		\begin{tabular}{@{}rr@{\qquad}rr@{\qquad}rr@{\qquad}rr@{\qquad}rr@{}}
			\toprule
			$n$ & $R(n)$ & $n$ & $R(n)$ & $n$ & $R(n)$ & $n$ & $R(n)$ & $n$ & $R(n)$ \\
			\midrule
			71 & 6003675 & 77 & 8329335 & 83 & 11291119 & 89 & 14966862 & 95 & 19465175 \\
			72 & 6343418 & 78 & 8769265 & 84 & 11835488 & 90 & 15638614 & 96 & 20289511 \\
			73 & 6716811 & 79 & 9243974 & 85 & 12413421 & 91 & 16347577 & 97 & 21174440 \\
			74 & 7102133 & 80 & 9715021 & 86 & 13022675 & 92 & 17085967 & 98 & 22064534 \\
			75 & 7492661 & 81 & 10212826 & 87 & 13649502 & 93 & 17853858 & 99 & 22976068 \\
			76 & 7904225 & 82 & 10739586 & 88 & 14285213 & 94 & 18652570 & 100 & 23912376 \\
			\bottomrule
		\end{tabular}
	\end{table*}

	\appendix

	\section{An Expression with a Fixed Number of Operations}

	We encode the finite tests in \eqref{eq:count} using powers, exact rational arithmetic, remainder and bitwise AND ($\bits$). Such closed expressions are known as arithmetic terms \cite{mazzanti,ps1,ps2}. The expression has fixed length, but the integers grow to order $n^7$ bits. Equation~\eqref{eq:set} is more practical.

	Put $B=2^{4n}$ and $Q=B^{n^2}$. For $q\in\{B,Q\}$ set
	\begin{gather*}
		A_q=\frac{B^{n^6}-1}{q-1},\qquad M_q=(q/2)A_q,\\
		S_q(X)=\frac{(M_q+X)\bits M_q}{q/2}.
	\end{gather*}
	Write $B^{n^6}=q^\ell$. If $X=\sum_{k=0}^{\ell-1}x_k q^k$ with integral $|x_k|<q/2$, then $S_q(X)=\sum_{k=0}^{\ell-1}[x_k\ge0]q^k$. Indeed, adding $M_q$ puts each coefficient in the digit range without carrying. Since $q$ is a power of two, the mask $M_q$ selects the highest bit of each digit.

	Use variables $(i,j,a,b,c,d)$ in that order. For $0\le r\le5$ define
	\begin{gather*}
		t_r=B^{n^r},\qquad
		u_r=\frac{1-(n+1)t_r^n+nt_r^{n+1}}{(1-t_r)(1-t_r^n)},\\
		T(P)=S_B\bigl(A_B P(u_0,u_1,u_2,u_3,u_4,u_5)\bigr).
	\end{gather*}
	To verify this substitution, let $G(t)=1+t+\dots+t^{n-1}$. Then $\prod_{r=0}^5G(t_r)=A_B$ by telescoping and $u_rG(t_r)=G(t_r)+t_rG'(t_r)=\sum_{k=1}^n k t_r^{k-1}$. For any integral polynomial $P$ of degree at most one in each variable, expansion of each monomial therefore gives $A_B P(u_0,\ldots,u_5)$ as a sum of powers of $B$. The coefficient at exponent $(i-1)+n(j-1)+n^2(a-1)+n^3(b-1)+n^4(c-1)+n^5(d-1)$ is $P(i,j,a,b,c,d)$, with each label running from $1$ to $n$. The tests below have $|P|\le 2n^4<B/2$, so $T(P)$ records $[P\ge0]$ at every position. Set
	\begin{align*}
		F&=bd(i-a)(j-c)-ac(b-i)(d-j),\\
		V&=T(a-b)+T(c-d)\\
		&\quad+\bigl(T(i-a-1)\bits T(b-i-1)\\
		&\qquad\bits T(F)\bits T(-F)\bigr).
	\end{align*}
	The first two terms flag invalid endpoint orders. For valid orders, the last term flags $a<i<b$ and $F=0$, which force $c<j<d$ by \eqref{eq:j}. Each group of $n^2$ digits in base $B$ runs through all $i,j$ for fixed $a,b,c,d$. Its value as a base-$Q$ digit is at most $3(Q-1)/(B-1)<Q/2$. Thus $S_Q(-V)$ flags precisely the zero groups, one per consecutive pair. Reduction modulo $Q-1$ adds these flags without wraparound since $n^4<Q-1$. This proves
	\[
		\boxed{R(n)=n^2+\bigl(S_Q(-V)\bmod (Q-1)\bigr).}
	\]

	\paragraph{Acknowledgment of AI Assistance}
	OpenAI's GPT-6.3 Astra model was used to derive the formulas and proofs in this manuscript, which were checked by the author.

\end{document}